\documentclass[a4paper]{article}
\usepackage{amsmath,amssymb,amsthm}
\usepackage{xcolor}
\usepackage{booktabs,graphicx}
\newtheorem{proposition}{Proposition}[section]
\newtheorem{lemma}{Lemma}[section]

\title{Spectral Correspondence and Bifurcation Analysis of
Differential-Algebraic Equations via~Stabilized~ODE~Completions}
\author{Qiyao Shi\thanks{Department of Mechanics and Aerospace Engineering,
Southern University of Science and Technology, Shenzhen 518055, China.
Corresponding author: Mingwu Li (limw@sustech.edu.cn).}
\and Mingwu Li\footnotemark[1]}
\date{}

\begin{document}
\maketitle

\begin{abstract}
\noindent
Numerical continuation and bifurcation analysis of
differential-algebraic equations (DAEs) often require
specialized algorithms to accommodate algebraic constraints.
In this work, we establish a unified framework that enables these
analyses for regular semi-explicit index-one DAEs by applying
existing ordinary differential equation (ODE) continuation tools
to stabilized ODE completions.
By deriving a block upper triangular representation of the
variational dynamics, we establish spectral correspondences
between the original DAE and its completion for equilibria,
periodic solutions, and quasiperiodic solutions.
The completion preserves the intrinsic spectra of the DAE
and introduces only strictly stable spectral components for
any positive stabilization parameter.
Consequently, numerical continuation, stability assessment,
and local bifurcation detection can be performed directly
on the completed ODE without explicitly eliminating the
algebraic variables. Two numerical examples, a continuous stirred-tank
reactor and a periodically forced elastic rod, demonstrate the
applicability of the framework.
\end{abstract}


\section{Introduction}
\label{sec:introduction}

Differential-algebraic equations (DAEs) arise naturally in the modeling of
dynamical systems governed by both differential equations and algebraic
constraints. They are widely encountered in multibody
dynamics~\cite{porthamiltonian2025multibody}, power
systems~\cite{bouterakos2025eigenvalue}, electrical
circuits~\cite{takamatsu2026index}, chemical
engineering~\cite{reaction2026kinetic}, and electrochemical
systems~\cite{huang2024minn}. As system parameters vary, nonlinear DAEs may
exhibit rich dynamical behavior, including
multistability~\cite{reram2024multistability}, self-sustained
oscillations~\cite{andrade2022continuation}, and various types of
bifurcations~\cite{ehrenstein2024generalization, rolling2026diffusion}.
Numerical continuation, combined with stability and bifurcation analysis,
provides a systematic means of investigating such behavior by tracing both
stable and unstable equilibrium and periodic solution branches and
identifying critical parameter values.

Considerable effort has been devoted to extending numerical continuation
and bifurcation analysis from ODEs to DAEs. Mangold et
al.~\cite{mangold2000diva} developed continuation and stability analysis
methods for large-scale index-one DAEs in DIVA, employing generalized
eigenvalue analysis for equilibria and a shooting method for periodic
orbits. Von Clausbruch et al.~\cite{clausbruch2006autodae} extended AUTO to
index-one DAEs by incorporating a generalized eigenvalue solver for
equilibrium stability analysis and bifurcation detection. More recently,
Andrade Neto et al. developed methods for the direct computation of Hopf
bifurcation points in high-index DAEs~\cite{andrade2019hopf} and
subsequently extended their framework to the continuation of periodic
orbits using orthogonal collocation~\cite{andrade2022continuation}. Despite
these developments, the differential-algebraic structure generally requires
dedicated numerical treatments for different continuation and stability
analysis problems. 

An alternative is to embed the dynamics of a DAE in an ordinary
differential equation (ODE). The resulting ODE can be analyzed
directly with existing continuation and bifurcation software such
as AUTO-07p~\cite{doedel2007auto} and COCO~\cite{dankowicz2013recipes}. An ODE
completion is an ODE whose solution set contains all solutions of the
original DAE. The idea of stabilized differentiation dates back to
Baumgarte~\cite{baumgarte1972stabilization}, who introduced artificial
constraint-residual dynamics to suppress constraint violations while
preserving the original constrained solutions. Ascher et
al.~\cite{ascher1994stabilization} subsequently developed a more general
framework for the stabilization of invariant manifolds. For general DAEs,
systematic approaches to constructing ODE completions have been developed
based on derivative arrays and least-squares
techniques~\cite{campbell1993leastsquares, okay2007additional,
okay2008completions}, as well as index reduction and constraint
stabilization~\cite{campbell2009completions}.

The ODE completions considered here introduce additional dynamics
outside the constraint manifold. Previous studies have characterized
these additional dynamics and investigated the placement of the associated
eigenvalues, particularly for linear DAEs~\cite{okay2007additional, okay2008completions,
okay2009timevarying, campbell2013eigenvalue}. While much of the existing
research has been motivated by numerical integration, constraint
preservation, and observer design~\cite{campbell2013eigenvalue}, the use of
stabilized completions for bifurcation analysis raises a different
question: how do the solutions and their stability properties in the
completed ODE correspond to those of the original DAE?
Standard ODE continuation tools identify local bifurcations by
monitoring equilibrium eigenvalues and Floquet multipliers.
For quasiperiodic solutions, Lyapunov exponents are used to assess
stability. The completion should therefore preserve the solutions
of the original DAE and their associated spectra while keeping
the additional modes stable.

In this work, we establish solution and spectral correspondences between
regular semi-explicit index-one DAEs and their stabilized ODE
completions. The
completion preserves equilibria and periodic orbits together with their
finite equilibrium eigenvalues and Floquet multipliers, respectively, and
adds strictly stable modes. For quasiperiodic solutions, we establish
Lyapunov spectral correspondence for almost every initial phase under
suitable regularity assumptions. These results enable the use of
standard ODE continuation algorithms for stability and bifurcation analysis
of DAEs without explicitly eliminating the algebraic variables.

The rest of this paper is organized as follows.
Section~\ref{sec:ode-completion} presents the stabilized ODE completion and
establishes the solution and spectral correspondences for equilibria,
periodic solutions, and quasiperiodic solutions.
Section~\ref{sec:completion-continuation} describes the numerical
implementation using COCO~\cite{dankowicz2013recipes} and
QuasiP~\cite{wu2025efficient, wu2026general}.
Section~\ref{sec:numerical-examples} demonstrates the
proposed approach through two examples. A continuous stirred-tank reactor
illustrates the continuation and bifurcation analysis of equilibria and
periodic solutions. An elastic rod in an oscillating sliding sleeve
illustrates torus bifurcations of periodic solutions and the continuation
and stability analysis of quasiperiodic solutions.
Section~\ref{sec:conclusions} concludes the paper.

\section{Solution and spectral correspondence}
\label{sec:ode-completion}

Numerical continuation and bifurcation analysis rely on the
computation of solution branches and their associated spectra.
Equilibrium eigenvalues and Floquet multipliers characterize
linear stability and guide local bifurcation
detection~\cite{seydel2009practical}. For quasiperiodic solutions,
Lyapunov exponents characterize the long-term growth rates of
infinitesimal perturbations. To use ODE continuation tools for DAEs,
we establish both solution and spectral correspondences between
the DAE and its completion within a unified variational framework.

\subsection{Stabilized ODE completion and solution correspondence}
\label{sec:completion-formulation}

Consider a semi-explicit differential-algebraic equation (DAE)
\begin{equation}
    \dot x=f(t,x,y,p),\qquad g(t,x,y,p)=0,
    \label{eq:completion-dae}
\end{equation}
with differential variables $x\in\mathbb R^n$, algebraic variables
$y\in\mathbb R^m$, and parameters $p\in\mathbb R^q$. We assume that $f$ and
$g$ are sufficiently smooth and that the algebraic Jacobian $g_y$ is
nonsingular in an open neighborhood of each solution considered,
so that the DAE is of index one. We fix the parameter value $p$
throughout the analysis.

Following the idea of stabilized
differentiation~\cite{baumgarte1972stabilization, ascher1994stabilization,
campbell2009completions}, we construct an ODE completion of
\eqref{eq:completion-dae} by imposing the residual dynamics $\dot g=-\alpha
g$, where $\alpha>0$ is constant. The resulting equations are
\begin{equation}
    \dot x=f(t,x,y,p),\qquad
    \dot y=-g_y^{-1}\bigl(g_t+g_xf+\alpha g\bigr).
    \label{eq:completion-ode}
\end{equation}
The term $g_t$ accounts for explicit time dependence in the algebraic
constraints. By the chain rule, along any solution of
\eqref{eq:completion-ode},
\begin{equation}
    \frac{\mathrm d}{\mathrm dt}g(t,x(t),y(t),p)
    =-\alpha g(t,x(t),y(t),p).
    \label{eq:residual-dynamics}
\end{equation}
Consequently,
\begin{equation}
    g(t,x(t),y(t),p)=e^{-\alpha(t-t_0)}g(t_0,x(t_0),y(t_0),p).
    \label{eq:completion-residual}
\end{equation}

\begin{proposition}[Equivalence for consistent initial values]
\label{prop:completion-consistency}
A trajectory with a consistent initial value, $g(t_0,x(t_0),y(t_0),p)=0$,
satisfies the DAE \eqref{eq:completion-dae} if and only if it satisfies the
completed ODE \eqref{eq:completion-ode}, within the region where $g_y$ is
nonsingular.
\end{proposition}
\begin{proof}
For a consistent initial value, \eqref{eq:completion-residual} implies that
the constraint residual remains identically zero throughout the interval of
existence of the completed ODE solution. The solution thus satisfies
\eqref{eq:completion-dae}. Conversely, differentiating the algebraic
constraint along a solution of \eqref{eq:completion-dae} gives
$g_t+g_xf+g_y\dot y=0$. Since $g_y$ is nonsingular and $g=0$, this is
equivalent to the second equation of \eqref{eq:completion-ode}.
\end{proof}
Within the region where $g_y$ is nonsingular, the DAE and its
completion have the same compact invariant sets for autonomous
systems. The same statement applies to periodically forced systems
in the extended state space that includes the forcing phase. Indeed, $g$ is
bounded on any such compact set. Invariance provides complete backward
trajectories, along which a nonzero residual would grow exponentially by
\eqref{eq:completion-residual}. Thus, the residual vanishes throughout the
set, and Proposition~\ref{prop:completion-consistency} gives the desired
correspondence.

\subsection{Variational dynamics}
\label{sec:variational}

Let $z_*(t)=(x_*(t),y_*(t))$ be a consistent trajectory, and let
$A_c(t)$ denote the state Jacobian of the completed vector field
evaluated along this trajectory. The variational equation of the completion is
\begin{equation}
    \delta\dot z=A_c(t)\delta z,\qquad
    \delta z=\begin{pmatrix}\delta x\\\delta y\end{pmatrix}.
    \label{eq:completed-variation}
\end{equation}

To distinguish the variational dynamics intrinsic to the DAE from the
additional dynamics introduced by the completion, we introduce a
time-dependent coordinate transformation. Specifically, we replace
$\delta y$ with
the constraint residual perturbation $\delta g=g_x\delta x+g_y\delta y$,
leading to the coordinate transformation
\begin{equation}
    \eta=\begin{pmatrix}\delta x\\\delta g\end{pmatrix}
    =P(t)\delta z,\qquad
    P(t)=\begin{pmatrix}I_n&0\\g_x&g_y\end{pmatrix}.
    \label{eq:residual-transform}
\end{equation}
The nonsingularity of $g_y$ ensures that $P(t)$ is invertible, with
\begin{equation}
    P(t)^{-1}=\begin{pmatrix}
        I_n & 0\\
        -g_y^{-1}g_x & g_y^{-1}
    \end{pmatrix}.
    \label{eq:residual-transform-inverse}
\end{equation}
Linearizing \eqref{eq:residual-dynamics} at fixed time gives $\frac{\mathrm
d}{\mathrm dt}\delta g=-\alpha\delta g$. Moreover, substituting $\delta
y=g_y^{-1}(\delta g-g_x\delta x)$ into $\delta\dot x=f_x\delta x+f_y\delta
y$ yields
\begin{equation}
    \dot\eta=B(t)\eta,\qquad
    B(t)=\begin{pmatrix}J(t)&C(t)\\0&-\alpha I_m\end{pmatrix},
    \label{eq:triangular-variation}
\end{equation}
where
\begin{equation}
    J(t)=f_x-f_yg_y^{-1}g_x,\qquad C(t)=f_yg_y^{-1}.
    \label{eq:reduced-jacobian}
\end{equation}
The relation between $B(t)$ and $A_c(t)$ follows directly from the
coordinate transformation $\eta=P(t)\delta z$:
\begin{equation*}
    \dot{\eta}
    =\dot{P}\delta z+P\delta\dot{z}
    =(\dot{P}+PA_c)P^{-1}\eta.
\end{equation*}
Comparing with $\dot{\eta}=B(t)\eta$, we obtain
\begin{equation}
    B(t)=\dot{P}(t)P^{-1}(t)
         +P(t)A_c(t)P^{-1}(t).
    \label{eq:variational_transformation}
\end{equation}
When $P(t)$ depends on time, $B(t)$ and $A_c(t)$ need not
be similar.

For the original DAE, consistent perturbations satisfy $\delta g=0$.
Restricting the variational dynamics to these perturbations yields
\begin{equation}
    \delta\dot x=J(t)\delta x.
    \label{eq:reduced-variation}
\end{equation}

Let $U(t)$ and $\Phi_c(t)$ denote the state transition matrices of the
variational equations \eqref{eq:reduced-variation} and
\eqref{eq:completed-variation}, respectively, with $U(t_0)=I_n$ and
$\Phi_c(t_0)=I_{n+m}$. Under the coordinate transformation $\eta=P(t)\delta
z$, we have
\begin{equation*}
    \eta(t)
    =P(t)\Phi_c(t)\delta z(t_0)
    =P(t)\Phi_c(t)P^{-1}(t_0)\eta(t_0).
\end{equation*}
Hence, the state transition matrix of the transformed variational equation
\eqref{eq:triangular-variation} is given by
\begin{equation}
    \Psi(t)=P(t)\Phi_c(t)P^{-1}(t_0).
    \label{eq:transformed-transition}
\end{equation}

\begin{lemma}[Block upper triangular representation]
\label{lem:variational-structure}
Along any consistent trajectory of the original DAE, the transformed state
transition matrix $\Psi(t)$ has the block upper triangular structure
\begin{equation}
    \Psi(t)=
    \begin{pmatrix}
        U(t) & H(t)\\
        0 & e^{-\alpha(t-t_0)}I_m
    \end{pmatrix},
    \label{eq:block_transition}
\end{equation}
where $H(t)\in\mathbb{R}^{n\times m}$.
\end{lemma}
\begin{proof}
Since $\Psi(t)$ is the state transition matrix of $\dot{\eta}=B(t)\eta$, it
satisfies
\[
    \dot\Psi(t)=B(t)\Psi(t),\qquad
    \Psi(t_0)=I_{n+m}.
\]
Partitioning $\Psi(t)$ as
\[
    \Psi(t)=
    \begin{pmatrix}
        \Psi_{11}(t) & \Psi_{12}(t)\\
        \Psi_{21}(t) & \Psi_{22}(t)
    \end{pmatrix},
\]
and using the block upper triangular structure of $B(t)$, we obtain
\[
    \dot\Psi_{21}=-\alpha\Psi_{21},\qquad
    \dot\Psi_{22}=-\alpha\Psi_{22}.
\]
The initial conditions $\Psi_{21}(t_0)=0$ and $\Psi_{22}(t_0)=I_m$ yield
\[
    \Psi_{21}(t)=0,\qquad
    \Psi_{22}(t)=e^{-\alpha(t-t_0)}I_m.
\]
Consequently, $\dot\Psi_{11}=J(t)\Psi_{11}$ with $\Psi_{11}(t_0)=I_n$,
implying $\Psi_{11}(t)=U(t)$. Setting $H(t)=\Psi_{12}(t)$ completes the
proof.
\end{proof}

In the block upper triangular form of
Lemma~\ref{lem:variational-structure}, the diagonal blocks
correspond to the DAE variational dynamics and the constraint
residual dynamics, respectively. This block structure provides
the basis for the spectral correspondences below.

\subsection{Spectral correspondence}
\label{sec:spectral-correspondence}

\subsubsection{Eigenvalues of equilibria}
\label{sec:completion-equilibria}

The spectral properties of stabilized ODE completions for linear
time-invariant DAEs have been investigated in previous studies
\cite{okay2008completions, campbell2013eigenvalue}. Here, we establish the
equilibrium spectral correspondence for nonlinear semi-explicit DAEs from
the variational structure established above.

At an equilibrium, the eigenvalues of $J$ characterize the linearized
dynamics of the DAE on the constraint manifold, as follows from
\eqref{eq:reduced-variation}. They correspond to the finite eigenvalues of
the linearized DAE.
\begin{proposition}[Equilibrium spectral correspondence]
\label{prop:completion-equilibria}
At any common equilibrium of the autonomous DAE and its ODE completion, the
eigenvalues of the completion consist of the finite eigenvalues of the
original DAE together with $m$ additional eigenvalues equal to $-\alpha$,
i.e.,
\begin{equation}
    \sigma(A_c)=\sigma(J)\uplus\{-\alpha\}^{m},
    \label{eq:equilibrium-spectrum}
\end{equation}
where $\sigma(\cdot)$ denotes the spectrum counted with algebraic
multiplicities, $\uplus$ denotes multiset union, and $\{-\alpha\}^{m}$
denotes $m$ copies of $-\alpha$.
\end{proposition}

\begin{proof}
At an equilibrium of the autonomous system, $P$ is constant.
Hence $\dot P=0$, and \eqref{eq:variational_transformation}
reduces to
\[
    PA_cP^{-1}=B=
    \begin{pmatrix}
        J & C\\
        0 & -\alpha I_m
    \end{pmatrix}.
\]
Taking the characteristic polynomial gives
\[
    \det(\lambda I_{n+m}-A_c)
    =\det(\lambda I_n-J)(\lambda+\alpha)^m,
\]
which proves \eqref{eq:equilibrium-spectrum}.
\end{proof}

\subsubsection{Floquet multipliers of periodic solutions}
\label{sec:completion-periodic}

Floquet theory for index-one DAEs characterizes the stability of periodic
solutions in terms of the Floquet multipliers associated with consistent
perturbations \cite{lamour1998floquet}. In our formulation, these
multipliers are the eigenvalues of the monodromy matrix of
\eqref{eq:reduced-variation}. For a $T$-periodic solution, this matrix is
$U(t_0+T)$.

\begin{proposition}[Floquet spectral correspondence]
\label{prop:completion-periodic}
Let $z_*(t)$ be a common $T$-periodic solution of \eqref{eq:completion-dae}
and \eqref{eq:completion-ode}, where $T$ is also a period of the explicit
time dependence of $f$ and $g$, if present. The Floquet multipliers of the
completion consist of those associated with consistent perturbations of the
original DAE and $m$ additional multipliers equal to $e^{-\alpha T}$, i.e.,
\begin{equation}
    \sigma(M_c)=\sigma(M_r)\uplus\{e^{-\alpha T}\}^{m},
    \label{eq:floquet-spectrum}
\end{equation}
where $M_c=\Phi_c(t_0+T)$ and $M_r=U(t_0+T)$ are the monodromy matrices of
the variational equations \eqref{eq:completed-variation} and
\eqref{eq:reduced-variation}, respectively.
\end{proposition}

\begin{proof}
Periodicity gives $P(t_0+T)=P(t_0)$. Applying
Lemma~\ref{lem:variational-structure} yields
\[
    P(t_0)M_cP^{-1}(t_0)=
    \begin{pmatrix}
        M_r & H(t_0+T)\\
        0 & e^{-\alpha T}I_m
    \end{pmatrix}.
\]
The similarity transformation and the block upper triangular structure of
the resulting matrix yield \eqref{eq:floquet-spectrum}.
\end{proof}

\subsubsection{Lyapunov exponents of quasiperiodic solutions}
\label{sec:lyapunov-spectrum}

For quasiperiodic solutions, the long-term growth rates of
infinitesimal perturbations are characterized by Lyapunov
exponents. Let $\Phi(t)$ be the state transition matrix
of an $N$-dimensional variational system with
$\Phi(t_0)=I_N$. The Lyapunov exponents are defined by
\begin{equation}
    \lambda_i =
    \lim_{t\to\infty}
    \frac{\log s_i(\Phi(t))}{t-t_0},
    \qquad i=1,\ldots,N,
    \label{eq:lyapunov-definition}
\end{equation}
whenever these limits exist, where $s_i(\Phi(t))$
denotes the $i$th singular value of $\Phi(t)$, ordered
in nonincreasing order. We denote the Lyapunov spectra
associated with $\Phi_c(t)$ and $U(t)$ by $\mathcal L_c$
and $\mathcal L_r$, respectively, with all exponents
counted with multiplicities.

Consider a quasiperiodic solution of the DAE represented by
\begin{equation}
    z_*(t)=Z(\theta(t)),\qquad
    \theta(t)=\theta_0+\omega(t-t_0),
\end{equation}
where $\theta\in\mathbb T^d$ with $\mathbb T^d$
denoting a $d$-dimensional phase torus,
$Z:\mathbb T^d\to\mathbb R^{n+m}$ is smooth and
$2\pi$-periodic in each component of $\theta$,
and the components of $\omega\in\mathbb R^d$ are
rationally independent. We assume that $J(t)$, $C(t)$, and $P(t)$ depend
continuously on the phase vector $\theta(t)$, with
$P(t)$ nonsingular for all phases on $\mathbb T^d$.

Under these assumptions, the block upper triangular
structure established in Lemma~\ref{lem:variational-structure}
leads to the following spectral correspondence.

\begin{proposition}[Lyapunov spectral correspondence]
\label{prop:lyapunov-spectrum}
For almost every initial phase $\theta_0\in\mathbb T^d$,
the Lyapunov spectra of the DAE and its ODE completion
satisfy
\begin{equation}
    \mathcal L_c=\mathcal L_r\uplus\{-\alpha\}^{m}.
    \label{eq:lyapunov-spectrum}
\end{equation}
\end{proposition}

\begin{proof}
Since $J(t)$ and $B(t)$ are continuous functions of
the phase on the compact torus $\mathbb T^d$,
Oseledets' multiplicative ergodic theorem
\cite{viana2014lectures} ensures the existence of
the Lyapunov spectra of $U(t)$ and $\Psi(t)$
for almost every initial phase $\theta_0$.
The proof proceeds in three steps.

\medskip
\noindent
\textit{Step 1. Invariance under the coordinate transformation.}

Since $P$ is continuous and nonsingular on the compact
torus $\mathbb T^d$, both $P(t)$ and $P^{-1}(t)$ are
uniformly bounded. Using the singular-value inequality
\[
    s_i(AXB)\leq\|A\|_2 s_i(X)\|B\|_2,
\]
where $\|\cdot\|_2$ denotes the matrix spectral norm,
we obtain from \eqref{eq:transformed-transition}
\[
    s_i(\Psi(t))
    \leq \|P(t)\|_2\|P^{-1}(t_0)\|_2
    s_i(\Phi_c(t)).
\]
Similarly, since
$\Phi_c(t)=P^{-1}(t)\Psi(t)P(t_0)$, we have
\[
    s_i(\Phi_c(t))
    \leq \|P^{-1}(t)\|_2\|P(t_0)\|_2
    s_i(\Psi(t)).
\]
Consequently, there exist constants $c_1,c_2>0$,
independent of $t$, such that
\[
    c_1s_i(\Phi_c(t))
    \leq s_i(\Psi(t))
    \leq c_2s_i(\Phi_c(t)),
\]
for $i=1,\ldots,n+m$. Taking logarithms and dividing
by $t-t_0$ gives
\[
    \frac{\log c_1}{t-t_0}
    \leq
    \frac{\log s_i(\Psi(t))-\log s_i(\Phi_c(t))}{t-t_0}
    \leq
    \frac{\log c_2}{t-t_0}.
\]
Letting $t\to\infty$, we obtain
\[
    \lim_{t\to\infty}
    \frac{\log s_i(\Psi(t))}{t-t_0}
    =
    \lim_{t\to\infty}
    \frac{\log s_i(\Phi_c(t))}{t-t_0}.
\]
Hence, $\Phi_c(t)$ and $\Psi(t)$ have the same
Lyapunov spectrum.

\medskip
\noindent
\textit{Step 2. Preservation of the original DAE spectrum.}

By Lemma~\ref{lem:variational-structure},
\[
    \Psi(t)=
    \begin{pmatrix}
        U(t) & H(t)\\
        0 & e^{-\alpha(t-t_0)}I_m
    \end{pmatrix}.
\]
The subspace $S=\mathbb R^n\times\{0\}$ is invariant
under $\Psi(t)$, since
\[
    \Psi(t)
    \begin{pmatrix}
        u\\0
    \end{pmatrix}
    =
    \begin{pmatrix}
        U(t)u\\0
    \end{pmatrix}.
\]
Thus, the variational dynamics restricted to $S$
coincide with those governed by $U(t)$.

By Oseledets' theorem, the Lyapunov spectrum of the
dynamics restricted to the invariant subspace $S$
is contained in that of the full dynamics, including
multiplicities. Therefore, we may write
\[
    \mathcal L(\Psi)
    =\mathcal L_r\uplus\{\gamma_1,\ldots,\gamma_m\},
\]
where $\gamma_1,\ldots,\gamma_m$ are the additional
Lyapunov exponents.

\medskip
\noindent
\textit{Step 3. Determination of the additional spectrum.}

For any initial perturbation
$v=\begin{pmatrix}u\\w\end{pmatrix}$ with $u\in\mathbb R^n$
and $0\ne w\in\mathbb R^m$,
the block upper triangular structure of $\Psi(t)$
gives
\[
    \|\Psi(t)v\|
    \geq e^{-\alpha(t-t_0)}\|w\|.
\]
Consequently,
\[
    \liminf_{t\to\infty}
    \frac{\log\|\Psi(t)v\|}{t-t_0}
    \geq-\alpha.
\]
Since any perturbation with a growth rate strictly
less than $-\alpha$ must belong to $S$, all such
growth rates are already included in $\mathcal L_r$,
counted with multiplicity. Hence, the additional
Lyapunov exponents satisfy
\[
    \gamma_j\geq-\alpha,\qquad j=1,\ldots,m.
\]

Since the product of the singular values of a square
matrix equals the absolute value of its determinant,
we have
\[
    |\det\Phi(t)|=\prod_{i=1}^{N}s_i(\Phi(t)).
\]
From \eqref{eq:lyapunov-definition}, it follows that
\begin{align*}
    \sum_{i=1}^{N}\lambda_i
    &=
    \lim_{t\to\infty}
    \frac{\sum_{i=1}^{N}\log s_i(\Phi(t))}{t-t_0}\\
    &=
    \lim_{t\to\infty}
    \frac{\log|\det\Phi(t)|}{t-t_0}.
\end{align*}
Applying this identity to $\Psi(t)$ and $U(t)$ gives
\begin{align*}
    \sum_{i=1}^{n+m}\lambda_i^\Psi
    &=
    \lim_{t\to\infty}
    \frac{\log|\det\Psi(t)|}{t-t_0}\\
    &=
    \lim_{t\to\infty}
    \frac{\log|\det U(t)|}{t-t_0}-m\alpha\\
    &=
    \sum_{i=1}^{n}\lambda_i^U-m\alpha.
\end{align*}
Since the Lyapunov spectrum of $U(t)$ is preserved,
we have
\[
    \sum_{j=1}^{m}\gamma_j=-m\alpha.
\]
Together with $\gamma_j\geq-\alpha$, this implies
\[
    \gamma_j=-\alpha,\qquad j=1,\ldots,m.
\]
Finally, since $\Phi_c(t)$ and $\Psi(t)$ have the
same Lyapunov spectrum, we obtain
\[
    \mathcal L_c=\mathcal L_r\uplus\{-\alpha\}^{m}.
\]
\end{proof}

\section{Numerical implementation}
\label{sec:completion-continuation}

The preceding theoretical results enable numerical continuation
and bifurcation analysis of DAEs using their stabilized ODE
completions. As established in Section~\ref{sec:ode-completion},
choosing $\alpha>0$ ensures that the additional spectral components
remain strictly within the corresponding stability regions and
thus do not interfere with stability assessment or local bifurcation
detection. In practice, excessively small values of $\alpha$ may
bring the additional spectral components close to the stability
boundaries, whereas excessively large values may increase
the stiffness of the completed ODE. The choice of $\alpha$ should
therefore account for the characteristic time scales of the system.

In the present work, numerical continuation of equilibria,
periodic solutions, and quasiperiodic solutions is performed
using the COCO toolbox \cite{dankowicz2013recipes,ahsan2022methods}.
For quasiperiodic solutions, the discretization of the
governing equations in the multidimensional phase domain
is performed using the QuasiP toolbox~\cite{quasiP}, based on the
formulations developed in
\cite{wu2025efficient,wu2026general}.
To facilitate the evaluation of the vector field and its
Jacobians required by the continuation algorithms, the
completed ODE \eqref{eq:completion-ode} is rewritten in
the form
\begin{equation}
    K\dot z=r,\qquad
    K=
    \begin{pmatrix}
        I_n & 0\\
        g_x & g_y
    \end{pmatrix},
    \qquad
    r=
    \begin{pmatrix}
        f\\
        -g_t-\alpha g
    \end{pmatrix}.
    \label{eq:implementation-form}
\end{equation}
The nonsingularity of $g_y$ ensures that $K$ is nonsingular.
The vector field $\dot z$ and its Jacobians required for
numerical continuation are evaluated by solving
\begin{equation}
    \begin{aligned}
        K\dot z &= r,\\
        K\frac{\partial\dot z}{\partial z}
        &= \frac{\partial r}{\partial z}
        - \frac{\partial K}{\partial z}\dot z,\\
        K\frac{\partial\dot z}{\partial p}
        &= \frac{\partial r}{\partial p}
        - \frac{\partial K}{\partial p}\dot z.
    \end{aligned}
    \label{eq:implementation-jacobians}
\end{equation}
We first solve $K\dot z=r$ for $\dot z$ at the given $(t,z,p)$.
We then substitute this value into the right-hand sides of the
last two equations and solve one linear system per column of
the state and parameter Jacobians, using the same coefficient
matrix $K$ throughout.

Numerical continuation of equilibria, periodic solutions,
and quasiperiodic solutions relies on the formulation of
a nonlinear algebraic system
\begin{equation}
    \mathcal R(u)=0,
\end{equation}
where $u$ collects the unknowns describing the solution
and the free continuation parameter. For equilibria, this
system is directly obtained by setting $\dot z=0$.
For periodic solutions, the boundary-value problem is discretized
using the collocation method implemented in the COCO toolbox
\cite{dankowicz2013recipes}. For quasiperiodic solutions, we use
QuasiP~\cite{wu2025efficient,wu2026general} to discretize the
governing equations in the multidimensional phase domain.

For a regular one-dimensional branch, let $u_k$ be the solution
at continuation step $k$, $v_k$ its unit tangent, and $\Delta s$
the step size. The predictor is
\begin{equation}
    D\mathcal R(u_k)v_k=0,\qquad \|v_k\|=1,\qquad
    u_{k+1}^{\mathrm{pred}}=u_k+\Delta s\,v_k .
    \label{eq:implementation-predictor}
\end{equation}
A Newton corrector solves
\begin{equation}
    \mathcal R(u_{k+1})=0,\qquad
    v_k^{\mathsf T}(u_{k+1}-u_{k+1}^{\mathrm{pred}})=0.
    \label{eq:implementation-corrector}
\end{equation}
The second equation restricts the correction to a hyperplane normal
to $v_k$. This parametrization can pass ordinary folds with respect to
the physical continuation parameter
\cite{seydel2009practical,dankowicz2013recipes}.

Along the computed solution branches, eigenvalues, Floquet
multipliers, and Lyapunov exponents are monitored for
equilibria, periodic solutions, and quasiperiodic solutions,
respectively, to assess linear stability and detect
potential bifurcations. The eigenvalues and Floquet
multipliers are computed using COCO, while the Lyapunov
exponents are computed using QuasiP through successive
state transition matrices and QR factorizations
\cite{wu2026general}. The spectral correspondences established
in Propositions~\ref{prop:completion-equilibria}--
\ref{prop:lyapunov-spectrum} allow the stability and local
bifurcation analysis of the original DAE to be performed
directly on its ODE completion.

\section{Numerical examples}
\label{sec:numerical-examples}

\subsection{A continuous stirred-tank reactor}

To demonstrate the continuation and bifurcation analysis of
equilibria and periodic solutions, we first consider the continuous
stirred-tank reactor (CSTR) studied by Andrade Neto
et al.~\cite{andrade2019hopf}. The model describes the
chemical reaction $A\rightleftharpoons B\rightarrow C$
subject to a chemical equilibrium constraint. The
dimensionless governing equations are given by
\begin{equation}
    \begin{aligned}
        \dot{x}_1 &= 1-x_1-x_4,\\
        \dot{x}_2 &= -x_2+x_4-x_5,\\
        \dot{x}_3 &= -(1+b)x_3+H_1x_4+H_2x_5+1+bc,\\
        0 &= x_5-D_a x_2\exp(-g/x_3),\\
        0 &= Kx_1-x_2,
    \end{aligned}
    \label{eq:cstrhopf:original}
\end{equation}
where $x_1$ and $x_2$ denote the dimensionless concentrations of $A$ and
$B$, $x_3$ the dimensionless reactor temperature, and $x_4$ and $x_5$
the dimensionless reaction rates. Here $D_a$ is the Damk\"ohler number,
$K$ is the equilibrium constant, $g$ is the activation-energy parameter,
$b$ characterizes heat transfer, $c$ is the normalized jacket temperature,
and $H_1$ and $H_2$ are the thermal reaction parameters. Following
\cite{andrade2019hopf}, we set
\begin{equation}
    \begin{gathered}
        g=30.4871,\qquad b=3.2207,\qquad H_1=6.7836,\\
        H_2=59.4390,\qquad K=54.7310.
    \end{gathered}
    \label{eq:cstrhopf:parameters}
\end{equation}
The Damk\"ohler number $D_a$ is varied with $c=4.9193$ fixed.
The published rounded parameter values are used throughout.

Since \eqref{eq:cstrhopf:original} is an index-two DAE,
an index reduction is performed before constructing
its ODE completion. Differentiating the chemical equilibrium 
constraint $Kx_1-x_2=0$ with respect to time and substituting the
first two differential equations, together with
$x_2=Kx_1$, yield the hidden constraint
\begin{equation}
    K-(1+K)x_4+x_5=0.
    \label{eq:cstrhopf:hidden}
\end{equation}
Replacing the second differential equation in
\eqref{eq:cstrhopf:original} with this hidden constraint gives a
semi-explicit DAE with differential and algebraic variables
\begin{equation}
    \xi=(x_1,x_3)^{\mathsf T},\qquad
    \eta=(x_2,x_4,x_5)^{\mathsf T},\qquad
    p=(D_a,c)^{\mathsf T}.
    \label{eq:cstrhopf:partition}
\end{equation}
The resulting system takes the form $\dot{\xi}=f(\xi,\eta,p)$,
$\mathcal G(\xi,\eta,p)=0$, with
\begin{equation}
    \begin{aligned}
        f&=\begin{pmatrix}
            1-x_1-x_4\\
            -(1+b)x_3+H_1x_4+H_2x_5+1+bc
        \end{pmatrix},\\
        \mathcal G&=\begin{pmatrix}
            Kx_1-x_2\\
            x_5-D_a x_2\exp(-g/x_3)\\
            (1+K)x_4-x_5-K
        \end{pmatrix}.
    \end{aligned}
    \label{eq:cstrhopf:indexone}
\end{equation}
The algebraic Jacobian is
\begin{equation}
    \mathcal G_\eta=
    \begin{pmatrix}
        -1 & 0 & 0\\
        -D_a\exp(-g/x_3) & 0 & 1\\
        0 & 1+K & -1
    \end{pmatrix},\qquad
    \det\mathcal G_\eta=1+K=55.7310.
    \label{eq:cstrhopf:regular}
\end{equation}
The reformulated DAE is therefore of index one throughout the physical
domain $x_3>0$. It is equivalent to the original system,
since the omitted differential equation can be recovered
by differentiating $x_2=Kx_1$ and using the hidden constraint.

\begin{figure}[htbp]
    \centering
    \includegraphics[width=\linewidth]{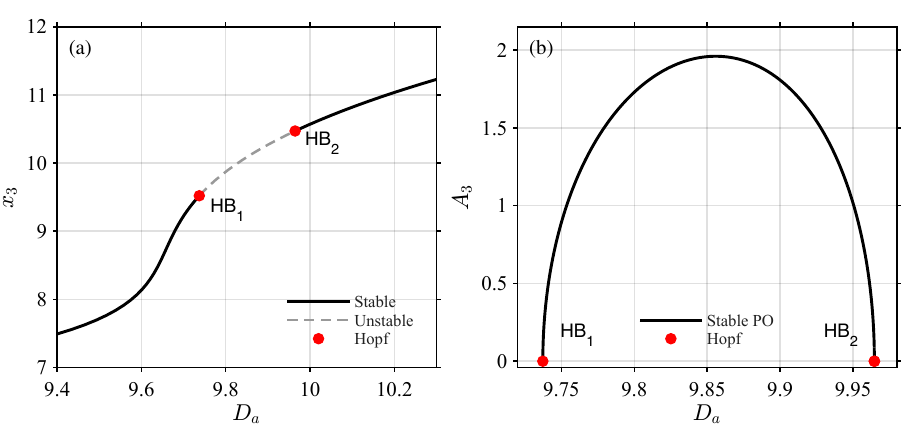}
    \caption{Bifurcation diagram of the CSTR model:
    (a) equilibrium temperature;
    (b) peak-to-peak temperature amplitude of periodic solutions,
    $A_3=\max_t x_3(t)-\min_t x_3(t)$.
    Solid black and dashed grey lines denote stable and
    unstable solutions, respectively. Red circles mark
    the Hopf bifurcation points.}
    \label{fig:cstrhopf:branches}
\end{figure}

Applying the stabilized completion to the index-one formulation gives
\begin{equation}
    \dot{\xi}=f,\qquad
    \dot{\eta}=-\mathcal G_\eta^{-1}
        \bigl(\mathcal G_\xi f+\alpha\mathcal G\bigr),
    \qquad \alpha=1.
    \label{eq:cstrhopf:completion}
\end{equation}
The resulting five-dimensional ODE is used for equilibrium and
periodic-orbit continuation in COCO~\cite{dankowicz2013recipes}.
Equilibrium and periodic solutions are continued with
respect to $D_a$, yielding the bifurcation diagram in
Fig.~\ref{fig:cstrhopf:branches}. Two Hopf bifurcations
are detected at $D_a\approx9.7373$ and $9.9646$, in close
agreement with the values reported in
\cite{andrade2019hopf}. A stable periodic branch connects
the two supercritical Hopf points, in contrast to the
unstable periodic solutions reported near HB$_2$
in \cite{andrade2019hopf}.

\begin{figure}[htbp]
    \centering
    \includegraphics[width=0.75\linewidth]
    {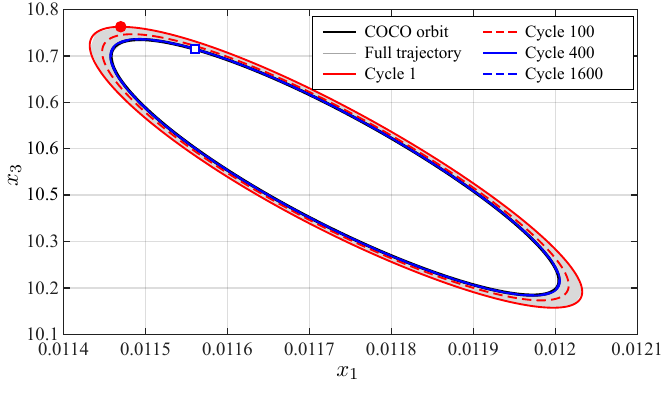}
    \caption{Convergence of a perturbed trajectory to the
    periodic orbit obtained by numerical continuation
    (black curve) at $D_a=9.960619$. The trajectory is
    obtained by direct integration of the index-one DAE
    using \texttt{ode15s}, with cycles 1, 100, 400,
    and 1600 highlighted in solid red, dashed red, solid blue,
    and dashed blue, respectively.}
    \label{fig:cstrhopf:trajectory}
\end{figure}

Direct time integration of the index-one DAE
\eqref{eq:cstrhopf:indexone} using \texttt{ode15s} supports the
stability observed near HB$_2$.
As shown in Fig.~\ref{fig:cstrhopf:trajectory}, the
perturbed trajectory converges to the periodic orbit
obtained by continuation, consistent with the stability
indicated by its Floquet multipliers.

\begin{figure}[htbp]
    \centering
    \includegraphics[width=\linewidth]{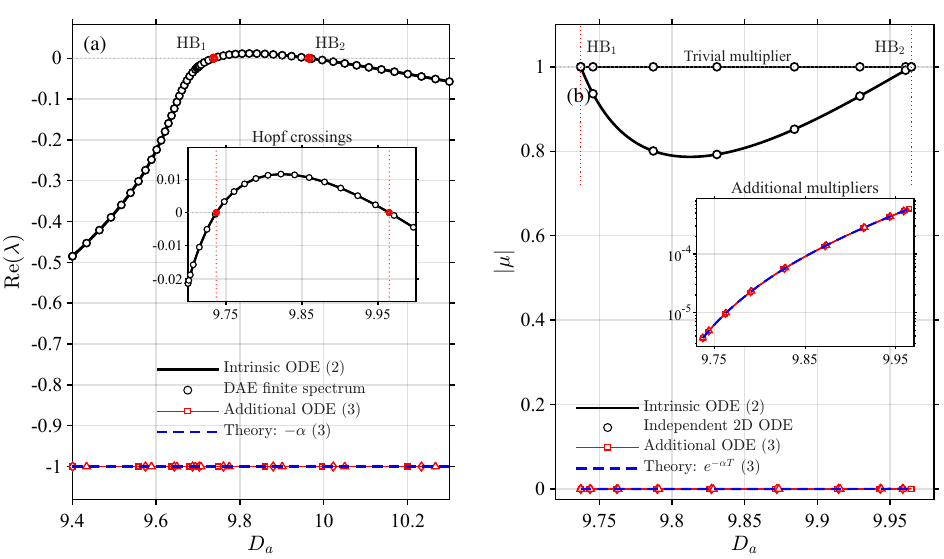}
    \caption{Spectral correspondence for the CSTR:
    (a) real parts of equilibrium eigenvalues;
    (b) moduli of Floquet multipliers.
    Solid lines represent the spectra of the completed ODE,
    and open circles denote independently computed reference
    spectra. Blue dashed lines indicate the theoretical
    additional spectral components, $-1$ and $\exp(-T)$,
    respectively. The inset shows the additional Floquet
    multipliers on a logarithmic scale.
    Red dots in (a) and vertical red dotted lines in (b)
    mark the Hopf points.}
    \label{fig:cstrhopf:spectra}
\end{figure}

To verify the spectral correspondence, the algebraic
variables are explicitly eliminated using
\begin{equation}
    x_2=Kx_1,\qquad
    x_4=\frac{K+x_5}{1+K},\qquad
    x_5=D_aKx_1\exp(-g/x_3).
\end{equation}
The reference eigenvalues and Floquet multipliers are
computed from the Jacobian and variational equations
of the resulting two-dimensional ODE, respectively,
with eight periodic orbits sampled for comparison.
As shown in Fig.~\ref{fig:cstrhopf:spectra}, the physical
spectra of the completed ODE agree with the reference
values, while the three additional eigenvalues and
Floquet multipliers agree with the theoretical
predictions of $-1$ and $\exp(-T)$, respectively.

\subsection{An elastic rod in an oscillating sliding sleeve}
\label{sec:rod}

\begin{figure}[htbp]
    \centering
    \includegraphics[width=0.50\linewidth]{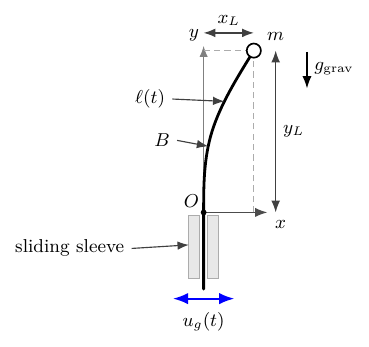}
    \caption{Elastic rod in a horizontally oscillating sliding sleeve,
    based on the mechanical model of Koutsogiannakis et
    al.~\cite{koutsogiannakis2023stabilization}. The centreline illustrates
    the geometry, and $(x_L,y_L)$ is measured from the moving exit $O$.}
    \label{fig:rod:schematic}
\end{figure}

To illustrate the method for a non-autonomous DAE, we consider
the dynamics of an elastic rod in an oscillating sliding sleeve,
as studied by Koutsogiannakis
et al.~\cite{koutsogiannakis2023stabilization}. As shown in
Fig.~\ref{fig:rod:schematic}, an inextensible rod of total length
$L$ and bending stiffness $B$ is partially constrained by a
vertical frictionless sleeve and carries an equivalent point mass
$m$ at its free end. The sleeve undergoes a prescribed horizontal
oscillation $u_g(t)=-\bar u_g\sin(\omega t)$, where
$\omega=2\pi\bar f$ and $\bar f$ is the excitation frequency. The
tip coordinates $(x_L,y_L)$ are measured relative to the moving
sleeve exit. We use the parameters of System B:
$L=0.8\,\mathrm{m}$, $B=1.4363\,\mathrm{N\,m^2}$,
$m=0.19697\,\mathrm{kg}$, $\bar u_g=0.005\,\mathrm{m}$,
$\zeta=0.005$, and $g_{\mathrm{grav}}=9.81\,\mathrm{m/s^2}$,
where $\zeta$ is the viscous damping ratio.

For this parameter set, the direct time integrations reported in
Fig.~12 of Ref.~\cite{koutsogiannakis2023stabilization} identify
two frequency ranges of sustained motion. In the low-frequency
range, the response is periodic from about $1.11$ to
$3.19\,\mathrm{Hz}$ and quasiperiodic from about $3.19$ to
$3.60\,\mathrm{Hz}$. In the high-frequency range, the response is
quasiperiodic from about $26.35$ to $28.00\,\mathrm{Hz}$ and
periodic at higher frequencies. Below the low-frequency range
and between the two ranges, the rod is drawn completely into
the sleeve. To examine the bifurcations associated with these
sustained responses, we use the stabilized ODE completion to
continue the periodic and quasiperiodic branches in $\bar f$
and assess their stability.

We parameterize the rod shape by the curvature at the sleeve exit
and the horizontal internal force. The governing equations of
Ref.~\cite{koutsogiannakis2023stabilization} then take the
following semi-explicit form:
\begin{equation}
    \begin{aligned}
        u' &= v_u,\qquad v' = v_v,\\
        v_u' &= -\frac{Ph}{\lambda^2}-Dv_u
                 -A\sin\tau+DA\cos\tau,\\
        v_v' &= \frac{Pr^2}{2\lambda^2}-Dv_v-\Gamma,\\
        0 &= u-\lambda a(r,h),\\
        0 &= v-\lambda b(r,h),\\
        0 &= c(r,h).
    \end{aligned}
    \label{eq:rod:dynamics}
\end{equation}
Here, primes denote differentiation with respect to
$\tau=\omega t$. The differential and algebraic variables are
$\boldsymbol{x}=(u,v,v_u,v_v)^{\mathsf T}$ and
$\boldsymbol{y}=(\lambda,r,h)^{\mathsf T}$, respectively, with
\begin{equation}
    u=\frac{x_L}{L_*},\qquad
    v=\frac{y_L}{L_*},\qquad
    \lambda=\frac{\ell}{L_*},\qquad
    r=\ell\theta_s(0),\qquad
    h=\frac{\ell^2N_x}{B},
    \label{eq:rod:states}
\end{equation}
where $L_*=0.15\,\mathrm{m}$ is the reference length,
$\ell$ is the exposed rod length, $\theta$ is the tangent
angle measured from the vertical, $s$ is the arclength
measured from the sleeve exit, and $N_x$ is the horizontal
internal force. The dimensionless coefficients are
\begin{equation}
    P=\frac{B}{m\omega^2L_*^3},\qquad
    A=\frac{\bar u_g}{L_*},\qquad
    \Gamma=\frac{g_{\mathrm{grav}}}{\omega^2L_*},\qquad
    D=2\zeta\sqrt{\frac{3P}{\lambda^3}}.
    \label{eq:rod:scales}
\end{equation}

The functions $a$, $b$, and $c$ in the algebraic constraints
are defined by
\begin{equation}
    a(r,h)=\int_0^1\sin\Theta\,\mathrm{d}\sigma,\qquad
    b(r,h)=\int_0^1\cos\Theta\,\mathrm{d}\sigma,\qquad
    c(r,h)=\Theta_\sigma(1),
    \label{eq:rod:shape}
\end{equation}
where $\Theta(\sigma)=\theta(\ell\sigma)$ is obtained from
the spatial initial-value problem
\begin{equation}
    \begin{gathered}
        \Theta_{\sigma\sigma}+h\cos\Theta
        +\tfrac12r^2\sin\Theta=0,\\
        \Theta(0)=0,\qquad \Theta_\sigma(0)=r,
    \end{gathered}
    \label{eq:rod:elastica}
\end{equation}
where $\sigma=s/\ell$. This initial-value problem is solved
using a fourth-order Runge--Kutta method.
The three algebraic constraints
enforce the tip coordinate compatibility and the
moment-free condition at the free end.
 
\begin{figure}[!htbp]
    \centering
    \includegraphics[width=\linewidth]{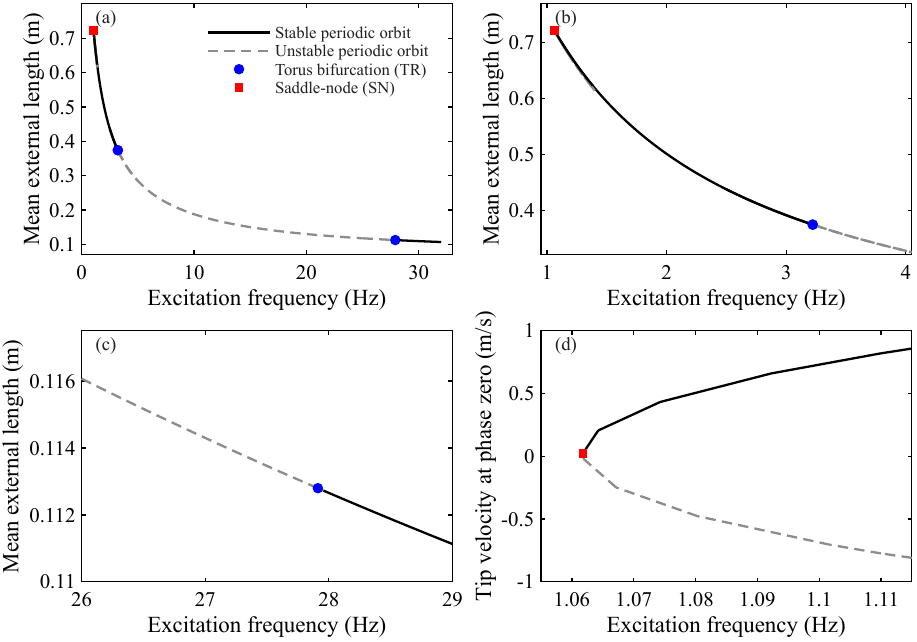}
    \caption{Forcing-periodic branch: (a) overall branch, (b) low-frequency
    region, (c) high-frequency region, and (d) fold resolved by the
    horizontal tip velocity relative to the sleeve at zero forcing phase.
    Black solid and grey dashed curves indicate stable and unstable
    solutions. Blue circles mark torus bifurcations (TR), and red
    squares mark the fold (SN).}
    \label{fig:rod:branch}
\end{figure}

The system is of index one wherever the algebraic Jacobian $g_y$ is
nonsingular. We apply the completion \eqref{eq:completion-ode} with
$\alpha_\tau=1$ and use COCO~\cite{dankowicz2013recipes} to continue
forcing-periodic solutions
in $\bar f$. Figure~\ref{fig:rod:branch} shows the branch using the mean
exposed length
\begin{equation}
    \langle\ell\rangle=\frac{L_*}{2\pi}\int_0^{2\pi}\lambda(\tau)
    \,\mathrm{d}\tau .
    \label{eq:rod:mean}
\end{equation}
Two torus bifurcations are detected on the principal
branch at excitation frequencies of $3.22156$ and
$27.91128\,\mathrm{Hz}$, delimiting an unstable segment of
periodic solutions. The low-frequency stable segment terminates
at a fold of periodic orbits at $1.06176\,\mathrm{Hz}$. The frequencies
of the two torus bifurcations are in close agreement with the
corresponding stability transitions at $3.19$ and
$28.00\,\mathrm{Hz}$ reported in Fig.~12 of
Ref.~\cite{koutsogiannakis2023stabilization}.

The stroboscopic map of the completion has four physical Floquet multipliers
and three additional multipliers. In the rescaled time $\tau=\omega t$, the 
forcing period
is $2\pi$. With $\alpha_\tau=1$, the three additional
Floquet multipliers are given by
\begin{equation}
    q=\exp(-2\pi\alpha_\tau)=\exp(-2\pi)
    \approx 1.86744\times10^{-3}.
    \label{eq:rod:artificial}
\end{equation}

\begin{figure}[!htbp]
    \centering
    \makebox[\linewidth][c]{%
        \includegraphics[width=\linewidth]{%
            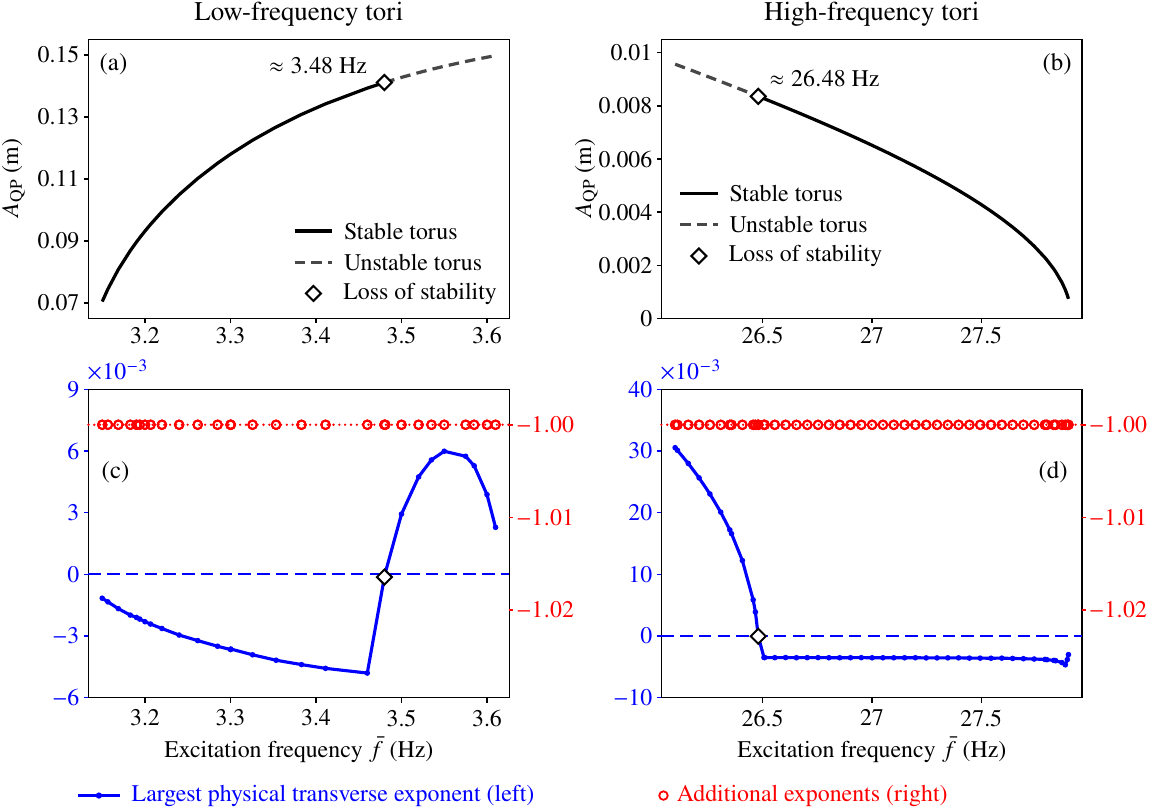}}
    \caption{Low- and high-frequency quasiperiodic branches. Panels
    (a) and (b) show the peak-to-peak variation $A_{\mathrm{QP}}$ of the
    exposed length at zero forcing phase. Black solid and grey dashed
    curves indicate stable and unstable tori, respectively.
    Open diamonds mark the sampled points near the loss
    of stability at approximately $3.48$ and $26.48\,\mathrm{Hz}$.
    Panels (c) and (d) show the largest physical
    transverse Lyapunov exponent (left axis) and the
    three additional Lyapunov exponents (right axis).
    The circles for all three exponents overlap.
    The dashed line marks zero on the left axis and the
    dotted line marks $-\alpha_\tau=-1$ on the right axis.}
    \label{fig:rod:quasiperiodic}
\end{figure}

Quasiperiodic responses in both the low- and high-frequency
regimes were reported by Koutsogiannakis
et al.~\cite{koutsogiannakis2023stabilization}.
Here, we use the QuasiP toolbox~\cite{wu2025efficient,wu2026general}
to continue the two quasiperiodic branches of the completed ODE
and assess their stability using Lyapunov exponents.
Figures~\ref{fig:rod:quasiperiodic}(a) and (b) show the
quasiperiodic branches emanating from the two torus
bifurcations. As indicated by the sign changes in the
largest physical transverse Lyapunov exponent in
Figs.~\ref{fig:rod:quasiperiodic}(c) and (d), the
low-frequency branch loses stability near
$3.48\,\mathrm{Hz}$ as the excitation frequency increases,
while the high-frequency branch loses stability near
$26.48\,\mathrm{Hz}$ as the excitation frequency decreases.
The three additional Lyapunov exponents agree with the theoretical
value $-\alpha_\tau=-1$ to within $1.64\times10^{-5}$.

\clearpage

\section{Conclusions}
\label{sec:conclusions}

In this work, we have established a unified framework for
numerical continuation and bifurcation analysis of regular
semi-explicit index-one DAEs through stabilized ODE completions.
By introducing a time-dependent coordinate transformation,
we derived a block upper triangular representation of the
variational dynamics and established the spectral correspondence
between the original DAE and its completion for equilibria,
periodic solutions, and quasiperiodic solutions.
The completion preserves the finite eigenvalues at equilibria
and the Floquet multipliers over a common period $T$ of the
solution and the equations. Under the assumptions of
Proposition~\ref{prop:lyapunov-spectrum}, it also preserves
the Lyapunov spectrum for almost every initial phase of a
quasiperiodic solution. In each case it adds $m$ spectral
components, where $m$ is the number of algebraic constraints.
These components are $-\alpha$, $\exp(-\alpha T)$, and $-\alpha$,
respectively. For any $\alpha>0$, these additional components are
strictly stable. Consequently, existing ODE
continuation algorithms can be directly employed for DAEs
without explicitly eliminating the algebraic variables or
modifying the underlying continuation algorithms.

We demonstrated the framework through two numerical examples. For the
continuous stirred-tank reactor, we detected two Hopf bifurcations
along the equilibrium branch and continued a stable branch of periodic
solutions from the first Hopf point. The computed equilibrium eigenvalues
and Floquet multipliers agreed with independently computed reference
spectra. For the elastic rod in an oscillating sliding sleeve, we detected
torus bifurcations along the periodic branch and continued the resulting
quasiperiodic branches, whose stability we assessed using Lyapunov exponents.
The three additional Lyapunov exponents agree with their theoretical
value. The framework also applies to higher-index DAEs that admit
an equivalent regular semi-explicit index-one formulation, as the
reactor example illustrates.

A natural extension of the present work is to establish
similar spectral correspondences between higher-index
DAEs and their ODE completions. This would require a
systematic treatment of hidden constraints and the
additional dynamics introduced by the completion.
Another direction is to extend the framework to
nonsmooth dynamical systems, where the evolution
of perturbations across switching events must
also be considered.

\end{document}